\documentclass[11pt]{amsart}

\usepackage{amsmath,amssymb,amsthm,mathtools}
\usepackage{microtype}
\usepackage[hidelinks]{hyperref}
\hypersetup{
  pdftitle={Linear stability and the nonbipartite gap for cycles in triangle-free graphs},
  pdfauthor={Zhenhua Lyu},
  pdfsubject={Extremal and stability results for cycle counts in triangle-free graphs},
  pdfkeywords={triangle-free graph, cycle count, stability, Turan graph}
}

\newtheorem{theorem}{Theorem}[section]

\newtheorem{lemma}[theorem]{Lemma}
\newtheorem{corollary}[theorem]{Corollary}
\newcommand{\dist}{\operatorname{dist}}
\newcommand{\e}{\mathrm e}

\title[Cycles in triangle-free graphs]{Linear stability and the nonbipartite gap for cycles in triangle-free graphs}

\author{Zhenhua Lyu}
\address{School of Science, Shenyang Aerospace University, Shenyang 110136, P. R. China}
\email{lyuzhh@outlook.com}
\date{}


\begin{document}

\begin{abstract}
Let \(c_n\) be the number of cycles in the balanced complete bipartite
graph \(T_2(n)\). For every fixed \(0<\rho\leq1\), we determine, up to
an additive \(o(n)\) term, the maximum edit distance from \(T_2(n)\)
among triangle-free graphs of order \(n\) with at least \(\rho c_n\)
cycles. For each parity of \(n\), the sharp linear coefficient has
exactly three jump discontinuities as a function of \(\rho\).
We also determine, for all sufficiently large \(n\), the unique
nonbipartite triangle-free graph of order \(n\) with the most cycles.
It has \((1/16+o(1))c_n\) cycles. We deduce the exact cycle-count
threshold for containment in \(T_2(n)\).
\end{abstract}

\maketitle

\section{Introduction}

All graphs are finite and simple. Write \(e(G)\) for the number of
edges of \(G\) and \(c(G)\) for the number of cycles, counted up to
rotation and reversal.
Durocher, Gunderson, Li and Skala~\cite{DurocherEtAl} conjectured
that, among all triangle-free graphs on $n\geq4$ vertices, the balanced
complete bipartite graph \(T_2(n):=K_{\lfloor n/2\rfloor,\lceil n/2\rceil}\)
uniquely maximizes $c(G)$.  Arman, Gunderson and
Tsaturian~\cite{ArmanGundersonTsaturian} proved the conjecture for
$n\geq141$.  Morrison, Roberts and Scott~\cite{MorrisonRobertsScott}
subsequently showed that, if $H$ has chromatic number
$k+1\geq3$ and contains a critical edge, then the Tur\'an graph $T_k(n)$
uniquely maximizes the number of cycles among $H$-free graphs for all
sufficiently large $n$.

Arman, Gunderson and Tsaturian~\cite[Section~6]{ArmanGundersonTsaturian}
also observed that, for \(\ell=o(n)\) and all sufficiently large \(n\),
every cycle maximizer among triangle-free graphs of order \(n\) with
\(\lfloor n^2/4\rfloor-\ell\) edges is contained in \(T_2(n)\).

We impose no restriction on the number of edges. How far from
\(T_2(n)\) can a triangle-free graph of order \(n\) be if it has
at least a fixed positive fraction of the maximum number of cycles?
How many cycles can it have if it is nonbipartite?

Write \(n=2m+p\), where \(p\in\{0,1\}\), and put \(c_n=c(T_2(n))\).
For graphs \(G,H\) of the same order, let \(\dist(G,H)\) be the
minimum number of edge additions and deletions that turn \(G\)
into a copy of \(H\). For \(0<\rho\leq1\), let
\(D_\rho(n)\) be the maximum of \(\dist(G,T_2(n))\) over all
triangle-free graphs \(G\) of order \(n\) with \(c(G)\geq\rho c_n\).

The answer depends on the imbalance of a complete bipartite graph,
that is, the absolute difference between its part sizes. Put
\[
 I_j(2)=\sum_{i\geq0}\frac{1}{i!(i+j)!},\qquad
 h_d=\frac{I_d(2)}{I_p(2)}\quad(d\equiv p\pmod 2,\ d\geq0).
\]
Here \(I_j\) is the modified Bessel function of the first kind.
For fixed \(p\) and each fixed nonnegative integer \(s\), the ratio
\(c(K_{m-s,m+p+s})/c_n\) tends to \(h_{p+2s}\) as \(m\to\infty\).
Increasing \(s\) makes balancing the parts more costly but leaves
less room for edge deletions. As we show in Section~\ref{sec:edits},
the first effect dominates for the steps from \(s=0\) to \(s=3\),
and the second dominates thereafter. Accordingly, let \(d_\rho\)
be the largest \(d\in\{p,p+2,p+4,p+6\}\) with \(h_d\geq\rho\).

\begin{theorem}\label{thm:linear}
For every fixed \(0<\rho\leq1\), along either parity of \(n\),
\[
 D_\rho(n)=\left(\frac{d_\rho-p}{2}+
 \frac14\log\frac{h_{d_\rho}}{\rho}+o(1)\right)n.
\]
\end{theorem}

The two terms correspond to balancing the parts and restoring missing
edges, respectively. As \(\rho\) decreases, the coefficient jumps at
\(h_{p+2},h_{p+4}\) and \(h_{p+6}\). For instance, it is
\(\frac14\log(1/\rho)\) for \(\rho>h_{p+2}\), but jumps to \(1\)
at \(\rho=h_{p+2}\). The graph responsible for this first jump is
\(U_n=K_{m-1,m+p+1}\). Its cycle ratio tends to \(h_{p+2}\) from
above by Lemma~\ref{lem:hosts}, and balancing its parts changes
\(n-1\) adjacencies.

Our second question has a classical counterpart for edges.
By a result of Erd\H{o}s and Gallai, independently obtained by
Andr\'asfai (see~\cite[Lemma~1]{Erdos}), every nonbipartite triangle-free
graph of order \(n\) has at most \(\lfloor(n-1)^2/4\rfloor+1\) edges.
The following family attains this bound~\cite[Section~1.1]{LiPeng}.
For \(n\geq5\), join two vertices \(u,v\) in a part of size \(m+p\)
of \(T_2(n)\). Split the opposite part into two nonempty sets and
keep one as the cross-neighbourhood of \(u\) and the other as that
of \(v\). Keep all other cross-edges. The disjoint neighbourhoods
rule out triangles, and a neighbour of each endpoint and a third
vertex on their side give a \(5\)-cycle through \(uv\).

Every such split gives \(m(m+p-1)+1\) edges, but the cycle counts
vary considerably. A split of sizes \(1,m-1\) simply subdivides an
edge of \(T_2(n-1)\), giving exactly \(c_{n-1}=O(c_n/n)\) cycles.
Let \(Q_n\) be the graph obtained by splitting the opposite part as
evenly as possible, and let \(M_n\) be the maximum number of cycles
in a nonbipartite triangle-free graph of order \(n\).

\begin{theorem}\label{thm:nonbip}
For all sufficiently large \(n\), the unique graph attaining \(M_n\),
up to isomorphism, is \(Q_n\). Moreover,
\[
 \frac{M_n}{c_n}=\frac1{16}+
 \frac{7}{8m}\left(p+\frac{I_{p+1}(2)}{I_p(2)}\right)+O(m^{-2}).
\]
\end{theorem}

Thus, for fixed \(\rho>1/16\) and sufficiently large \(n\), every
triangle-free graph of order \(n\) with at least \(\rho c_n\) cycles
is bipartite.
The strict inequality is necessary since \(c(Q_n)>c_n/16\).
A higher threshold forces a balanced bipartition.

\begin{corollary}\label{cor:contain}
Let \(G\) be a triangle-free graph of sufficiently large order \(n\).
If \(G\) is not isomorphic to a spanning subgraph of \(T_2(n)\), then
\[
 c(G)\leq c(U_n),
\]
with equality if and only if \(G\cong U_n\).
\end{corollary}

Both proofs reduce to counting cycles in a nearly balanced complete
bipartite graph after edge deletions. Lin, Wang and
Yu~\cite[Lemma~2.4]{LinWangYu} recently estimated the loss of cycles
from missing cross-edges in nearly balanced multipartite graphs
with at least three parts. In the bipartite case,
Lemma~\ref{lem:delete} gives the limiting proportion of surviving
cycles in terms of the degree sequence of the graph formed by the
deleted edges. If each vertex loses \(o(n)\) edges, deleting
\((\alpha+o(1))n\) edges leaves a proportion \(\e^{-4\alpha}+o(1)\).
An internal edge, on the other hand, forces its endpoints to have
disjoint cross-neighbourhoods. The four positions next to these
endpoints on a typical alternating cycle account for the factor \(1/16\).

\section{Cycles in complete bipartite graphs}\label{sec:hosts}

Write \((x)_k=x(x-1)\cdots(x-k+1)\). For \(2\leq a\leq b\), put
\(d=b-a\). An ordered list of \(k\) vertices from each part gives an
alternating cycle, with \(k\) choices of its first vertex in the
smaller part and two directions. Hence, on setting \(j=a-k\),
\begin{equation}\label{eq:count}
 c(K_{a,b})=\sum_{k=2}^a\frac{(a)_k(b)_k}{2k}
 =\frac{a!b!}{2a}\sum_{j=0}^{a-2}\frac{a}{(a-j)j!(j+d)!}.
\end{equation}
If \(b\geq a+2\), moving one vertex from the larger part to the
smaller one strictly increases this count. Indeed, each old
\(2k\)-cycle count is multiplied by
\[
 \frac{(a+1)(b-k)}{(a+1-k)b}
 =1+\frac{k(b-a-1)}{(a+1-k)b}>1.
\]
In particular, no bipartite graph of order \(n\) has more than \(c_n\)
cycles.

Put \(\mu_j=I_{j+1}(2)/I_j(2)\). We need the first correction to
the limiting ratio when \(\rho=h_d\).

\begin{lemma}\label{lem:hosts}
Let \(a=m-s,\ b=m+p+s,\ d=p+2s\), with \(s\) a fixed nonnegative
integer. Then
\begin{equation}\label{eq:ratio}
 \frac{c(K_{a,b})}{c_n}=h_d\left(1+
 \frac{s(s+p+1)+\mu_d-\mu_p}{m}+O(m^{-2})\right).
\end{equation}
If \(2K\) is the length of a uniformly chosen cycle of \(K_{a,b}\),
then
\[
 \mathbb E(a-K)=\mu_d+O(m^{-1}),\qquad
 \mathbb E[(a-K)^2]=O(1).
\]
\end{lemma}

\begin{proof}
By \eqref{eq:count}, the probability that \(a-K=j\) equals
\(w_j/\sum_{i=0}^{a-2}w_i\), where
\(w_j=a/((a-j)j!(j+d)!)\). For \(j\leq a/2\),
\[
 \frac{a}{a-j}=1+\frac ja+O(j^2/a^2).
\]
For \(j>a/2\) the sum of \(j^2w_j\) is at most
\(a^3\sum_{j>a/2}1/j!\), smaller than any fixed inverse power of \(a\).
Since \(\sum_{j\geq1} j/(j!(j+d)!)=I_{d+1}(2)\), it follows that
\[
 \sum_j w_j=I_d(2)+\frac{I_{d+1}(2)}a+O(a^{-2}),\qquad
 \sum_j jw_j=I_{d+1}(2)+O(a^{-1}).
\]
The same estimates give \(\sum_j j^2 w_j=O(1)\), proving both
moment assertions.

To compare the cycle counts, write \(S_{a,d}=\sum_{j=0}^{a-2}w_j\).
Since \(a=m-s\) and \(s\) is fixed, we have
\[
 \frac{S_{a,d}}{S_{m,p}}
 =h_d\frac{1+\mu_d/m+O(m^{-2})}{1+\mu_p/m+O(m^{-2})}
 =h_d\left(1+\frac{\mu_d-\mu_p}{m}+O(m^{-2})\right).
\]
The ratio of the factorial prefactors in \eqref{eq:count} is
\[
 \frac{m}{m-s}\prod_{i=1}^s\frac{m+p+i}{m-i+1}
 =1+\frac{s(s+p+1)}m+O(m^{-2}).
\]
Multiplying the two ratios gives \eqref{eq:ratio}.
\end{proof}

Two consequences will be useful. First, if \(a+b=n\) and
\(|a-b|\to\infty\), then \(c(K_{a,b})/c_n\to0\). To see this,
fix the parity \(p\) of \(n\). For each fixed \(s\geq0\), repeated
balancing gives \(c(K_{a,b})\leq c(K_{m-s,m+p+s})\) for all large
\(m\). By \eqref{eq:ratio},
\[
 \limsup_{m\to\infty}\frac{c(K_{a,b})}{c_{2m+p}}\leq h_{p+2s}.
\]
Letting \(s\to\infty\) gives zero since \(I_j(2)\leq\e/j!\).
This holds for both parities.

Second, for \(s=0\) the factorial prefactor is
\((m!)^2(m+1)^p/(2m)\). Stirling's formula and
\((1+1/(2m))^{2m+1}\to\e\) give
\begin{equation}\label{eq:stirling}
 c_n=(1+o(1))\pi I_p(2)\left(\frac{n}{2\e}\right)^n.
\end{equation}
This estimate also appears in~\cite{ArmanGundersonTsaturian}.

\section{A bipartite reduction}\label{sec:reduction}

For a partition \(V(G)=A\dot\cup B\), call an edge internal if its
ends lie in the same part. We use the following two results, stated
for the forbidden graph \(K_3\), to find a partition with few
internal edges.

\begin{lemma}[{\cite[Lemma~3.2]{MorrisonRobertsScott}}]\label{lem:mrs-cycle-bound}
There are constants $\beta,\kappa>0$ such that the following holds for all
sufficiently large $n$. Let $G$ be a triangle-free graph on $n$ vertices with
\[
 \beta n\leq e(G)\leq\lfloor n^2/4\rfloor-10n.
\]
Put $\lambda=1-\sqrt{1-4e(G)/(n-3)^2}$. Then
\[
 c(G)\leq \kappa n^2\left(\frac{\lambda n}{2}\right)^n
          \exp\left\{\frac{3}{\lambda}-\lambda n\right\}.
\]
\end{lemma}

\begin{lemma}[{\cite[Theorem~1.4]{RobertsScott}}]\label{lem:rs-stability}
Let $f(n)\geq0$ satisfy $f(n)=o(n^2)$.  If $G$ is an $n$-vertex
triangle-free graph with $e(G)\geq\lfloor n^2/4\rfloor-f(n)$, then
there is a partition $V(G)=A\mathbin{\dot\cup}B$ such that
\[
 e(G[A])+e(G[B])=O\!\left(\frac{f(n)^{3/2}}{n}\right).
\]
\end{lemma}

\begin{lemma}\label{lem:reduce}
Fix \(\rho>0\). If \(G\) is triangle-free of order \(n\) and
\(c(G)\geq\rho c_n\), then there is a partition \(A\dot\cup B\)
with \(o(n)\) internal edges and \(\bigl||A|-|B|\bigr|=O_\rho(1)\).
The graph \(H\) consisting of the cross-edges satisfies
\[
 c(G)=c(H)+o(c_n).
\]
\end{lemma}

\begin{proof}
We first show that \(e(G)\geq n^2/4-O_\rho(n\log n)\).
Since each cycle is determined by its edge set,
\(2^{e(G)}\geq\rho c_n\), so \(e(G)/n\to\infty\) by
\eqref{eq:stirling}. We can assume \(e(G)\leq\lfloor n^2/4\rfloor-10n\),
as otherwise the bound is immediate. Lemma~\ref{lem:mrs-cycle-bound}
and \eqref{eq:stirling} give
\begin{equation}\label{eq:log}
 \log\rho\leq 2\log n+n(\log\lambda+1-\lambda)+3/\lambda+O(1).
\end{equation}
Rationalizing \(1-\sqrt{1-x}\) gives \(1-\sqrt{1-x}\geq x/2\)
for \(0\leq x\leq1\). Thus \(\lambda\geq2e(G)/(n-3)^2\)
and \(1/\lambda=o(n)\). If \(\lambda\leq\e^{-2}\), the
right side of \eqref{eq:log} is at most \(-n+o(n)\), a contradiction.
Hence \(3/\lambda=O(1)\). Now
\[
 \log\lambda+1-\lambda
 =-\int_\lambda^1\frac{1-t}{t}\,dt
 \leq-\frac{(1-\lambda)^2}{2}.
\]
It follows that \(n(1-\lambda)^2=O_\rho(\log n)\). Since
\(4e(G)=(n-3)^2(1-(1-\lambda)^2)\), this proves the edge bound.
Lemma~\ref{lem:rs-stability} with \(f(n)=C_\rho n\log n\) now gives
a partition with \(q=O_\rho(\sqrt n(\log n)^{3/2})=o(n)\)
internal edges.

We count cycles using these edges by the contraction argument
of Morrison, Roberts and Scott~\cite{MorrisonRobertsScott}.
At most \(2^q=o(c_n)\) cycles use only internal edges. Fix a
nonempty set \(R\) of \(r\) internal edges and consider cycles
whose internal edges are exactly \(R\) and which use a cross-edge.
If any such cycle exists, \(R\) consists of vertex-disjoint paths.

Orient the cycle and record the direction of each of these paths.
Replace each path by one symbol in its own part, keeping every
other vertex as a separate symbol. There are \(n-r\) symbols
available, and the cycle becomes an alternating cyclic list of
distinct symbols. The list and the recorded directions recover the
cycle: the edge entering a path ends at its first vertex, and the
edge leaving it starts at its last. This also works for a list
of two symbols, by going from one to the other and back.

There are at most \(2^r\) direction choices. Lists of length at least
four are oriented cycles in the complete bipartite graph on the
symbols, so there are at most \(2c_{n-r}\) such lists. There are at
most \((n-r)^2\leq c_{n-r}\) shorter lists for large \(n\), since
\(n-r\geq n-q\to\infty\). By \eqref{eq:stirling}, uniformly for
\(1\leq r\leq q\) and some absolute constant \(L\),
\[
 \frac{c_{n-r}}{c_n}\leq L\left(\frac{2\e}{n}\right)^r
 \left(1-\frac rn\right)^{n-r}\leq L\left(\frac{2\e}{n}\right)^r.
\]
Summing over the \(\binom qr\) choices of \(R\) gives
\[
 \frac{c(G)-c(H)}{c_n}
 \leq \frac{2^q}{c_n}+3L\sum_{r=1}^q\binom qr
 \left(\frac{4\e}{n}\right)^r
 \leq o(1)+3L\bigl(\exp(4\e q/n)-1\bigr)=o(1).
\]
Finally \(c(K_{|A|,|B|})\geq c(H)\geq(\rho-o(1))c_n\),
so the imbalance is bounded by Section~\ref{sec:hosts}.
\end{proof}

\section{Missing edges and edit distance}\label{sec:edits}

We next count the cycles that survive when edges are deleted from a
nearly balanced complete bipartite graph. For example, fix
\(0<\alpha<1/2\) and delete \(\lfloor\alpha n\rfloor\) edges.
As the next lemma shows, the limiting proportion of surviving
cycles is \(\e^{-4\alpha}\) if the deleted edges form a matching,
but only \((1-2\alpha)^2\) if they form a star.

\begin{lemma}\label{lem:delete}
Let \(a+b=n\), \(|a-b|=O(1)\), and \(F\subseteq E(K_{a,b})\).
Write \(d_1\geq\cdots\geq d_n\) for the degrees in the graph
with edge set \(F\). Suppose \(|F|/n\to\alpha<\infty\) and
\(d_i/n\to\delta_i\) for each fixed \(i\). Then
\(D=\sum_i\delta_i\leq\alpha\) and
\begin{equation}\label{eq:survival}
 \frac{c(K_{a,b}-F)}{c(K_{a,b})}
 \longrightarrow \exp\{-4(\alpha-D)\}\prod_{i\geq1}(1-2\delta_i)^2
 \leq \exp(-4\alpha).
\end{equation}
The limit equals \(\exp(-4\alpha)\) if and only if
\(\Delta(F)=o(n)\), where \(\Delta(F)=d_1\).
\end{lemma}

\begin{proof}
The sum of the first \(h\) degrees counts at most \(\binom h2\)
edges twice. Thus \(\sum_{i\leq h}d_i\leq |F|+\binom h2\), which
gives \(D\leq\alpha\) by taking \(n\to\infty\) first and then
\(h\to\infty\).

Choose \(h=h(n)\to\infty\) so slowly that \(h^2=o(n)\) and
\(\sum_{i\leq h}|d_i/n-\delta_i|=o(1)\). For example, for each
integer \(j\) choose increasing thresholds \(N_j\geq j^3\) such
that the sum through \(j\) is at most \(1/j\) for \(n\geq N_j\),
and take \(h=j\) on \([N_j,N_{j+1})\). Let \(W\) consist of
the first \(h\) vertices and \(F_0\) of the edges of \(F\)
avoiding \(W\). Then
\[
 |F_0|=|F|-\sum_{i\leq h}d_i+O(h^2)=(\alpha-D)n+o(n),
 \qquad
 \Delta(F_0)\leq \frac{2|F|}{h+1}=o(n).
\]

Choose a cycle \(Z\) uniformly in \(K_{a,b}\). Conditional on its
length \(2K\), we may generate it by taking independent uniform
permutations of the two parts and interlacing their first \(K\)
entries cyclically. We call the remaining positions unused. Each
\(2K\)-cycle has the same number of such representations.
By Lemma~\ref{lem:hosts},
\(\mathbb E(n-2K)=O(1)\).
Let \(\mathcal A\) be the event that \(Z\) avoids all edges of \(F\)
incident with \(W\), and put \(X=|E(Z)\cap F_0|\).
For every fixed integer \(r\geq0\) we claim that
\begin{equation}\label{eq:joint}
 \mathbb E[\mathbf 1_{\mathcal A}(X)_r]\longrightarrow
 P[4(\alpha-D)]^r,\qquad P=\prod_{i\geq1}(1-2\delta_i)^2,
\end{equation}
where \((X)_0=1\). Since \(0\leq\delta_i\leq1/2\), the partial
products defining \(P\) decrease to a nonnegative limit.

The variable \((X)_r\) counts ordered \(r\)-tuples of distinct edges
of \(F_0\) on \(Z\). We sum the probabilities that such a tuple occurs
and \(\mathcal A\) holds. First fix a tuple forming a matching.
Given \(K\), there are
\((2K)^r+O_r(n^{r-1})\) ways to place these edges in disjoint
pairs of consecutive positions: each edge has \(2K\) choices and
a collision fixes one choice up to a bounded number of possibilities.
The parts determine the order of the two labels in each pair.
Each placement has probability \(1/((a)_r(b)_r)\), so the probability
that all prescribed edges occur is
\[
 \frac{\mathbb E[(2K)^r]+O_r(n^{r-1})}{(a)_r(b)_r}
 =\left(\frac4n\right)^r(1+o(1)).
\]

Here we used \(0\leq n^r-(2K)^r\leq r n^{r-1}(n-2K)\).

Now expose the positions of the labels in \(W\), conditional on the
length and a placement. Each such label is absent with probability
\(O_r((n-2K)/n)\). For two specified labels in \(W\), the probability
that both occur and are within two steps of each other is \(O_r(1/n)\).
Indeed, once the first is placed, at most four of the \(n/2+O_r(1)\)
possible positions for the second, including unused positions, are
too close. The same estimate applies to proximity to any prescribed
position. By the union bound, except with probability
\[
 O_r\bigl((h(n-2K)+h^2)/n\bigr),
\]
all labels in \(W\) are present and their \(2h\) neighbouring
positions are distinct and unfilled. We can replace the labels
there by independent uniform draws from the respective full parts
at a cost of \(O_r(h^2/n)\) in probability: this bounds the chance
of a repetition or a previously exposed label.

If \(b_i\) is the size of the part opposite vertex \(i\), the
probability of avoiding the forbidden neighbours in these independent
draws is
\[
 \prod_{i\leq h}(1-d_i/b_i)^2=P+o(1).
\]
Indeed \(b_i=n/2+O(1)\), so \(\sum_{i\leq h}|d_i/b_i-2\delta_i|=o(1)\);
the difference of the finite products is at most twice this sum.
For each length, the sum of the probabilities of all placements
of the prescribed matching is \(O_r(n^{-r})\). Thus the total
contribution of the exceptional cases, averaged over \(K\), is
\[
 O_r\left(n^{-r}\frac{h\,\mathbb E(n-2K)+h^2}{n}\right)
 =o(n^{-r}).
\]
Each matching tuple therefore contributes \((4/n)^r(P+o(1))\)
uniformly, even if \(P=0\). The empty placement gives the claim
for \(r=0\).

For \(r\geq2\) there are at most
\(O_r(|F_0|^{r-1}\Delta(F_0))=o(n^r)\) nonmatching tuples:
choose an adjacent pair first and then the other edges. Each tuple
has probability \(O_r(n^{-r})\) of occurring, even without \(\mathcal A\).
Indeed, if its edges form \(l\) disjoint paths, there are
\(O_r(n^l)\) placements and \(r+l\) specified labels. Each placement
has probability \(O_r(n^{-r-l})\), giving the bound. A cycle
component must be the whole sampled cycle, with \(O_r(1)\)
placements of \(r\) labels; all other cases are impossible.
Thus the nonmatching tuples contribute \(o(1)\) in total.
Since \(|F_0|/n\to\alpha-D\), for each fixed \(r\geq1\) we obtain
\[
 \mathbb E[\mathbf 1_{\mathcal A}(X)_r]
 =\bigl((|F_0|)_r+o(n^r)\bigr)
   \left(\frac4n\right)^r(P+o(1))+o(1)
 \longrightarrow P[4(\alpha-D)]^r.
\]

Finally, for every integer \(l\geq0\), inclusion-exclusion gives
\[
 \sum_{r=0}^{2l+1}\frac{(-1)^r}{r!}\mathbb E[\mathbf 1_{\mathcal A}(X)_r]
 \leq\Pr\{\mathcal A,\ X=0\}\leq
 \sum_{r=0}^{2l}\frac{(-1)^r}{r!}\mathbb E[\mathbf 1_{\mathcal A}(X)_r].
\]
Let \(n\to\infty\) and then \(l\to\infty\). The middle probability
is the required cycle ratio, and both bounds tend to
\(P\exp\{-4(\alpha-D)\}\) by \eqref{eq:joint}.

For \(0\leq x\leq1/2\) we have \((1-2x)^2\leq\e^{-4x}\), with
equality only at \(x=0\). Applying this bound to all factors except
the first gives
\[
 P\exp\{-4(\alpha-D)\}
 \leq (1-2\delta_1)^2\exp\{-4(\alpha-\delta_1)\}
 \leq \exp(-4\alpha).
\]
The last inequality is strict if \(\delta_1>0\). If \(\delta_1=0\),
then every \(\delta_i\) is zero, so \(P=1\) and \(D=0\).
Since \(\Delta(F)/n\to\delta_1\), this proves the equality criterion.
\end{proof}

\begin{proof}[Proof of Theorem~\ref{thm:linear}]
Fix a parity and choose an extremal graph \(G\) for each \(n\).
Apply Lemma~\ref{lem:reduce} and write
\(H=K_{m-s,m+p+s}-F\), where \(s=O_\rho(1)\).
We first check that \(|F|=O_\rho(n)\). Choose \(C\) with
\(\e^{-4C}<\rho\). If \(|F|\geq\lfloor Cn\rfloor\) infinitely
often, take that many edges from \(F\) and pass to a subsequence
on which their ordered degrees divided by \(n\) converge at each
fixed index. Such a subsequence exists by diagonal extraction.
By Lemma~\ref{lem:delete}, even these deletions alone leave at most
\((\e^{-4C}+o(1))c_n\) cycles, contradicting
\(c(H)\geq(\rho-o(1))c_n\).

Pass to a subsequence realizing the limit superior of \(D_\rho(n)/n\).
After a further extraction we may fix \(s\) and assume \(|F|/n\to\alpha\)
and \(d_i/n\) converges for every fixed \(i\). With \(d=p+2s\),
Lemmas~\ref{lem:hosts} and~\ref{lem:delete} give
\[
 \rho\leq h_d\e^{-4\alpha}.
\]
Delete the \(o(n)\) internal edges and restore \(F\). Moving \(s\)
vertices from the larger part to the smaller now changes exactly
\(s(n-s)\) pairs, one for each pair with exactly one moved vertex.
Thus \(h_d\geq\rho\) and
\begin{equation}\label{eq:best}
 \frac{D_\rho(n)}n\leq s+\alpha+o(1)
 \leq \frac{d-p}{2}+\frac14\log\frac{h_d}{\rho}+o(1).
\end{equation}

To maximize the last expression, note that
\(I_j(2)=(j+1)I_{j+1}(2)+I_{j+2}(2)\) by the defining series.
Hence \(\mu_j=1/(j+1+\mu_{j+1})\) and
\(1/(j+2)<\mu_j<1/(j+1)\), so \(\mu_j\) decreases strictly.
Increasing \(d\) by two changes the coefficient in
\eqref{eq:best} by \(1+\frac14\log(\mu_d\mu_{d+1})\). Since
\[
 \mu_5\mu_6>\frac{1}{(6+1/7)(7+1/8)}>\e^{-4},
 \qquad \mu_6\mu_7<\frac{1}{56}<\e^{-4},
\]
the coefficient increases up to \(d=p+6\) and then decreases.
The best feasible choice is therefore \(d_\rho\). Each of the
first three increases is strict, giving a positive jump of
\(1+\frac14\log(h_d/h_{d-2})\) at \(\rho=h_d\) for
\(d=p+2,p+4,p+6\). Between these thresholds the coefficient is
continuous.

For the reverse bound take \(d=d_\rho,\ s=(d-p)/2\). If \(h_d>\rho\),
choose \(0\leq\alpha<\frac14\log(h_d/\rho)\). Delete a set \(F\)
of \(\lfloor\alpha n\rfloor\) edges of bounded maximum degree from
\(K_{m-s,m+p+s}\). For example, cyclic shifts give edge-disjoint
matchings covering the smaller part. Take a fixed number of these
matchings greater than \(2\alpha\) and stop at the required number
of edges.
By \eqref{eq:ratio} and \eqref{eq:survival} the resulting graph
has cycle ratio tending to \(h_d\e^{-4\alpha}>\rho\).

Consider any copy of \(T_2(n)\) on the same vertex set. Its
partition is obtained from that of \(K_{m-s,m+p+s}\) by switching
a set \(S\) of \(j\) vertices. Exchanging the two target parts if
necessary, we may assume \(j\leq n/2\). Also \(j\geq s\), since the
part of size \(m-s\) must have a net gain of at least \(s\) vertices.

Let \(\partial S\) consist of all unordered pairs with exactly one
vertex in \(S\). The switch changes precisely the \(j(n-j)\) pairs
in \(\partial S\). A pair in \(F\cap\partial S\) is absent both
after deletion and in the target graph, so it requires no edit.
Thus the exact number of edits needed for this target is
\[
 |F\setminus\partial S|+|\partial S\setminus F|
 =|F|+j(n-j)-2|F\cap\partial S|.
\]
Since \(|F\cap\partial S|\leq j\Delta(F)\), this is at least
\[
 |F|+j(n-j)-2j\Delta(F)\geq |F|+sn-O(1).
\]
Indeed, subtracting the value at \(j=s\) from the left-hand side
gives \((j-s)(n-j-s-2\Delta(F))\geq0\) for large \(n\), since
\(s\leq j\leq n/2\) and \(s,\Delta(F)=O(1)\).
This lower bound holds for every copy of
\(T_2(n)\). Hence \(\liminf D_\rho(n)/n\geq s+\alpha\).
Letting \(\alpha\) increase to \(\frac14\log(h_d/\rho)\)
proves the desired lower bound when \(h_d>\rho\).

If \(h_d=\rho\), take \(F=\varnothing\). For \(s>0\) the correction
in \eqref{eq:ratio} is positive since \(\mu_p<1\); for \(s=0\) the
graph is \(T_2(n)\) itself. The same distance estimate with
\(\alpha=0\) completes the proof.
\end{proof}

\section{The nonbipartite maximum}\label{sec:nonbip}

First allow both the side containing \(uv\) and the split of the
opposite side in \(Q_n\) to vary. Write \(A,B\) for the parts,
\(u,v\in A\), with \(a=|A|\), \(b=|B|\) and
\(\{a,b\}=\{m,m+p\}\). Let \(S,T\) be the cross-neighbourhoods
of \(u,v\), respectively, where \(B=S\dot\cup T\),
\(|S|=s\), \(|T|=t\). Denote the resulting graph by \(Q\).

\begin{lemma}\label{lem:split}
Let \(2K\) be the length of a uniform cycle of \(K_{a,b}\).
For \(a,b\geq4\),
\begin{equation}\label{eq:split}
 \frac{c(Q)}{c_n}
 =1-\frac{\mathbb E K}{a}
 +\frac{(s)_2(t)_2}{(b)_4}
  \frac{\mathbb E[K(K-3)_+]}{(a)_2},
 \qquad (x)_+=\max\{x,0\}.
\end{equation}
For fixed \(a,b\) the maximum occurs exactly when \(|s-t|\leq1\).
For this split, writing \(a=m+\epsilon\), we have
\begin{equation}\label{eq:orientation}
 \frac{c(Q)}{c_n}=\frac1{16}+\frac{7(\epsilon+\mu_p)}{8m}
 +O(m^{-2}).
\end{equation}
\end{lemma}

\begin{proof}
Identify \(u,v\) to a vertex \(w\) and discard the resulting loop.
This gives \(K_{a-1,b}\). Each cycle of this smaller graph lifts
uniquely to a cycle of \(Q\) that either omits at least one of \(u,v\)
or uses \(uv\). Indeed, leave a cycle avoiding \(w\) unchanged.
If both neighbours of \(w\) lie in \(S\), replace \(w\) by \(u\);
if both lie in \(T\), use \(v\). If one lies in each set, replace
\(w\) by the edge \(uv\) in the forced order. Conversely these
operations are reversed by identification. Thus this class contributes
\(c(K_{a-1,b})/c_n=1-\mathbb E K/a\), the probability of omitting a
specified vertex of \(A\) in the original complete bipartite graph.

The remaining cycles contain both \(u,v\) but not \(uv\).
Given \(K=k\), the two vertices must be nonconsecutive in the
cyclic order of the \(A\)-positions, since otherwise they share
a neighbour in \(B\). There are \(k\) choices for the position of
\(u\) and \((k-3)_+\) for \(v\), out of \((a)_2\) ordered placements
including unused positions. Their four distinct neighbouring positions
in \(B\) must receive two labels from \(S\) and two from \(T\) in
prescribed pairs. This gives the second term in \eqref{eq:split}.

Since \(a,b\geq4\), we have \(\Pr\{K=4\}>0\), so the coefficient
of \((s)_2(t)_2\) in \eqref{eq:split} is positive.
The numerator \((s)_2(t)_2=st(st-b+1)\) vanishes if
\(\min(s,t)<2\) and otherwise increases strictly with \(st\).
Hence the optimal split is as equal as possible. For this split,
\(st=b^2/4+O(1)\), and therefore
\[
 \frac{(s)_2(t)_2}{(b)_4}
 =\frac{b^4/16-b^3/4+O(b^2)}{b^4-6b^3+O(b^2)}
 =\frac1{16}+\frac1{8m}+O(m^{-2}).
\]
Put \(\lambda=\epsilon+\mu_p\). Since \(a-K=\epsilon+(m-K)\),
Lemma~\ref{lem:hosts} with the smaller part of size \(m\) gives
\(\mathbb E(a-K)=\lambda+O(m^{-1})\) and
\(\mathbb E[(a-K)^2]=O(1)\). The quantities \(K(K-3)_+\) and
\(K(K-3)\) differ only when \(K=2\), and then by two.
Expanding \(K=a-(a-K)\) therefore gives
\begin{align*}
 \mathbb E[K(K-3)_+]&=a^2-(2\lambda+3)a+O(1),\\
 \frac{\mathbb E[K(K-3)_+]}{(a)_2}
 &=1-\frac{2\lambda+2}{m}+O(m^{-2}).
\end{align*}
Substitution in \eqref{eq:split} gives
\[
 \frac{c(Q)}{c_n}
 =\frac1{16}+\frac1m\left(\lambda+\frac18-
    \frac{2\lambda+2}{16}\right)+O(m^{-2}),
\]
which is \eqref{eq:orientation}.
\end{proof}

\begin{proof}[Proof of Theorem~\ref{thm:nonbip}]
Let \(G\) attain \(M_n\). By \eqref{eq:orientation},
\(c(G)\geq c(Q_n)=(1/16+o(1))c_n\). Apply
Lemma~\ref{lem:reduce} with any fixed \(\rho\in(0,1/16)\), and let
\(A,B\) be the resulting parts and \(H\) the graph of cross-edges.
There is an internal edge \(uv\), say in \(A\), since \(G\) is
nonbipartite. For a vertex \(w\) write \(r_w\) for the fraction
of the opposite part adjacent to \(w\) in \(G\). Then
\(r_u+r_v\leq1\), as \(u,v\) have no common neighbour.

For any set \(W\) of at most four vertices, we have, uniformly in \(W\),
\[
 \frac{c(H)}{c(K_{|A|,|B|})}
 \leq \prod_{w\in W}r_w^2+O(1/n).
\]
Indeed, sample a cycle in \(K_{|A|,|B|}\) as in the proof of
Lemma~\ref{lem:delete}. With probability \(1-O(1/n)\), all vertices
of \(W\) occur and their neighbouring positions are distinct and
unoccupied by \(W\). For the cycle to lie in \(H\), both positions
next to each \(w\) must receive neighbours of \(w\). Replacing
the at most eight draws by independent uniform draws from the
respective parts changes this probability by \(O(1/n)\).

Take \(W=\{u,v\}\) and put \(d=\bigl||A|-|B|\bigr|\).
Since \(d\) is bounded, Lemma~\ref{lem:hosts} gives
\(c(K_{|A|,|B|})/c_n=h_d+o(1)\). Using \(c(G)=c(H)+o(c_n)\)
and \(r_ur_v\leq(r_u+r_v)^2/4\), we obtain
\[
 \frac1{16}-o(1)\leq\frac{c(G)}{c_n}
 \leq h_d(r_ur_v)^2+o(1)
 \leq \frac{h_d}{16}+o(1).
\]
The series defining \(I_d(2)\) gives \(h_d\leq h_{p+2}<1\) for
\(d\geq p+2\). Thus \(d=p\) for all sufficiently large \(n\).
Also \(r_ur_v\to1/4\), so \(r_u,r_v\to1/2\) since \(r_u+r_v\leq1\).

If a second internal edge exists along a subsequence, take \(W\)
to be the set of endpoints of both edges. The product bound gives
\[
 \frac1{16}-o(1)
 \leq (r_ur_v)^2\prod_{w\in W\setminus\{u,v\}}r_w^2+o(1).
\]
Since \((r_ur_v)^2\to1/16\) and \(r_w\leq1\), every additional
endpoint has \(r_w\to1\). The two fractions for the second edge
then sum to \(3/2+o(1)\) if it meets \(uv\), and to \(2+o(1)\)
otherwise. Both contradict the disjointness of the two
cross-neighbourhoods.

We can now complete \(G\) to a graph \(Q\) as above. Join \(u\)
to every vertex of \(B\) adjacent to neither \(u\) nor \(v\), and
add all missing edges between \(A\setminus\{u,v\}\) and \(B\).
The completion is triangle-free. For any added edge \(xy\) with
\(x\in A\), choose in \(Q\) another neighbour \(y'\) of \(x\)
in \(B\) and a vertex \(x'\in A\setminus\{u,v,x\}\). This is
possible for large \(n\) since \(r_u,r_v\to1/2\).
Then \(xyx'y'x\) is a new \(4\)-cycle.
Thus any proper completion would increase the cycle count.
Lemma~\ref{lem:split} forces the balanced split. For odd \(n\),
\eqref{eq:orientation} favours \(a=m+1\) over \(a=m\) by
\(7/(8m)+O(m^{-2})>0\) in the ratio. All balanced splits on the
chosen side are equivalent under relabelling. This proves
uniqueness and the stated expansion.
\end{proof}

\begin{proof}[Proof of Corollary~\ref{cor:contain}]
Since \(U_n\) is connected, its bipartition is unique up to exchange.
Its imbalance is \(p+2\), so it is not contained in \(T_2(n)\). Any bipartite graph
outside this containment class has a bipartition of imbalance at
least \(p+2\). By the strict balancing inequality in
Section~\ref{sec:hosts} it has at most \(c(U_n)\) cycles. Equality
requires imbalance \(p+2\) and no missing cross-edges, since every
edge of \(U_n\) lies on a \(4\)-cycle for large \(n\).
Finally,
\[
 \lim_{m\to\infty}\frac{c(U_n)}{c_n}
 =h_{p+2}=\mu_p\mu_{p+1}>
 \frac1{(p+2)(p+3)}\geq\frac1{12}>\frac1{16}.
\]
Thus Theorem~\ref{thm:nonbip} rules out nonbipartite graphs for large \(n\).
\end{proof}

\section*{Declarations}

\noindent\textbf{Funding.}
This work was supported by the Basic Scientific Research Project of
the Liaoning Provincial Department of Education (No.~320226062).

\smallskip
\noindent\textbf{Competing interests.}
The author declares no competing interests.

\smallskip
\noindent\textbf{Data availability.}
No datasets were generated or analysed in this study.

\smallskip
\noindent\textbf{Declaration of generative AI and AI-assisted technologies
in the manuscript preparation process.}
The author used ChatGPT (OpenAI) to discuss proof strategies, check
intermediate calculations and assist in drafting and revising the text.
The author reviewed the suggestions and takes full responsibility
for the mathematical arguments and the final manuscript.


\begin{thebibliography}{99}

\bibitem{ArmanGundersonTsaturian}
A.~Arman, D.~S. Gunderson and S.~Tsaturian,
Triangle-free graphs with the maximum number of cycles,
\emph{Discrete Math.} \textbf{339} (2016), 699--711.
\href{https://doi.org/10.1016/j.disc.2015.10.008}{doi:10.1016/j.disc.2015.10.008}.

\bibitem{DurocherEtAl}
S.~Durocher, D.~S. Gunderson, P.~C. Li and M.~Skala,
Cycle-maximal triangle-free graphs,
\emph{Discrete Math.} \textbf{338} (2015), 274--290.
\href{https://doi.org/10.1016/j.disc.2014.10.002}{doi:10.1016/j.disc.2014.10.002}.

\bibitem{Erdos}
P.~Erd\H{o}s,
On a theorem of Rademacher--Tur\'an,
\emph{Illinois J. Math.} \textbf{6} (1962), 122--127.
\href{https://doi.org/10.1215/ijm/1255631811}{doi:10.1215/ijm/1255631811}.

\bibitem{LiPeng}
Y.~Li and Y.~Peng,
The maximum spectral radius of non-bipartite graphs forbidding short odd cycles,
\emph{Electron. J. Combin.} \textbf{29} (2022), no.~4, Paper No.~4.2.
\href{https://doi.org/10.37236/11236}{doi:10.37236/11236}.

\bibitem{LinWangYu}
J.~Lin, X.~Wang and G.~Yu,
Sharp linear Tur\'an remainders for cycle and edge extremality,
preprint (2026).
\href{https://arxiv.org/abs/2610.12109}{arXiv:2610.12109}.

\bibitem{MorrisonRobertsScott}
N.~Morrison, A.~Roberts and A.~Scott,
Maximising the number of cycles in \mbox{graphs} with forbidden subgraphs,
\emph{J. Combin. Theory Ser. B} \textbf{147} (2021), 201--237.
\href{https://doi.org/10.1016/j.jctb.2020.03.006}{doi:10.1016/j.jctb.2020.03.006}.

\bibitem{RobertsScott}
A.~Roberts and A.~Scott,
Stability results for graphs with a critical edge,
\emph{European J. Combin.} \textbf{74} (2018), 27--38.
\href{https://doi.org/10.1016/j.ejc.2018.07.004}{doi:10.1016/j.ejc.2018.07.004}.

\end{thebibliography}
\end{document}